\documentclass[a4paper,12pt,reqno]{amsart}

\usepackage{amsmath}
\usepackage{amscd}
\usepackage{amssymb}
\usepackage{mathrsfs}
\usepackage{mathtools}
\usepackage[dvipsnames]{xcolor}
\usepackage[left=2.5cm,right=2.5cm,bottom=3cm,top=3cm]{geometry}
\usepackage[colorlinks=true,linkcolor=MidnightBlue,citecolor=MidnightBlue,urlcolor=MidnightBlue]{hyperref}

\newtheorem{theorem}{Theorem}[section]
\newtheorem{lemma}[theorem]{Lemma}

\theoremstyle{definition}

\theoremstyle{remark}
\newtheorem{remark}[theorem]{Remark}
\numberwithin{equation}{section}
\newcommand{\ddc}{\sqrt{-1}\partial\bar\partial}
\newcommand{\om}{\omega}
\newcommand{\omz}{\omega_X}
\newcommand{\PSH}{\operatorname{PSH}}
\newcommand{\Vol}{\operatorname{Vol}}

\newcommand{\reft}[1]{Theorem~{\rm \ref{#1}}}
\newcommand{\refl}[1]{Lemma~{\rm \ref{#1}}}

\title[Green Function Estimates and Local Volume Noncollapsing]{Green Function Estimates and Local Volume Noncollapsing under \(L^p\) Volume Density Condition}
\author{Weiqi Zhang and Yashan Zhang}
\address{Hunan University, Changsha, China}
\email{weiqizhang@hnu.edu.cn}
\email{yashanzh@hnu.edu.cn}

\begin{document}
\maketitle
\begin{abstract}
We prove an optimal local volume noncollapsing estimate, with a logarithmic correction, for compact K\"ahler manifolds under $L^p$ volume density condition.
\end{abstract}

\section{Introduction}

\subsection{Background and motivation} Geometric estimates for compact K\"ahler manifolds without a lower Ricci
curvature bound have been remarkably developed by Guo--Phong--Song--Sturm
\cite{GPSS,GPSS2,GPSS3}. An essential ingredient is the use of auxiliary
complex Monge--Amp\`ere equations, following the method of
Guo--Phong--Tong \cite{GPT}. Further related developments can be found in \cite{DNVu,GuedjTo,Liu,NV,Vu,ZlZzl,ZZgreen,ZZentropy}.

As a sequel of our previous work on optimal geometric estimates under $q$-Nash entropy condition \cite{ZZentropy}, this paper focuses on the endpoint problem corresponding to $L^p$ norm bound. To be more precise, we now introduce necessary notations.
Let \(X\) be a connected compact K\"ahler manifold of complex
dimension \(n\geq2\), equipped with a K\"ahler metric \(\omz\).
For each K\"ahler metric \(\om\) on \(X\), set
\[
 V_\om=\int_X\om^n,\qquad
 f=\frac1{V_\om}\frac{\om^n}{\omz^n}.
\]
Given \(A,K>0\) and \(1<p\leq\infty\), we consider K\"ahler
metrics satisfying
\begin{equation}\label{eq:hyp}
 \int_X\om\wedge\omz^{n-1}\leq A,\qquad
 \|f\|_{L^p(X,\omz^n)}\leq K.
\end{equation}
With these notations, the above-mentioned results in \cite{GuedjTo,GPSS,GPSS2,Vu} state that for any (small) number $\varepsilon>0$, there is a positive number $c_\varepsilon>0$, depending on $X,\omega_X,n,A,p,K$ and $\varepsilon$ such that for any K\"ahler metric satisfying (\refeq{eq:hyp}) the followings hold:
\begin{equation}\label{vol-epsilon}
      \frac{V_\omega(B_\omega(x,R))}{V_\omega(X)}\ge c_\varepsilon R^{2n+\varepsilon}, \,\,\forall x\in X, \,\,\forall R\in (0,1].
\end{equation}
Given the vital importance of local volume non-collapsing, one naturally wonders that it is possible to extend the estimate (\refeq{vol-epsilon}) to an optimal version. In our previous work \cite{ZZgreen}, by further developing the idea in \cite{GPSS} and using a modified auxiliary Monge-Amp\`ere equation, the local volume non-collapsing (\refeq{vol-epsilon}) has been improved to, for any $\tilde{\epsilon}>0$,
\begin{equation}\label{vol-log}
      \frac{V_\omega(B_\omega(x,R))}{V_\omega(X)}\ge c_{\tilde{\epsilon}}\frac{R^{2n}}{\log^{2n+\tilde{\epsilon}} (e/R)}.
\end{equation}
\subsection{Main results: optimal volume noncollapsing.} We improve the exponent of the logarithmic term in (\refeq{vol-log}) and construct an example showing that the logarithmic term is necessary and that the exponent of logarithmic term in \eqref{vol-opt} is optimal. 

\begin{theorem}\label{main-vol}
Let \((X,\omz)\) be as above. For any \(A,K>0\) and
\(1<p\leq\infty\), there is a constant
\(c=c(X,\omz,n,A,p,K)>0\) such that every
K\"ahler metric satisfying \eqref{eq:hyp} there holds
\begin{equation}\label{vol-opt}
      \frac{V_\omega(B_\omega(x,R))}{V_\omega(X)}\ge c \frac{R^{2n}}{\log^n (e/R)}, \forall x\in X, \forall R\in(0,1].    
\end{equation}

\end{theorem}

To show optimality of the exponent of logarithmic term, it suffices to construct the example under the $L^\infty$ bound for volume density, as explained in Section \ref{sec:examples}. More precisely, on any given compact K\"ahler manifold $(X,\omega_X)$ of complex dimension \(n\ge2\) and fixed $x\in X$, there exists a sequence of smooth metrics $\{\om_j\}$ such that
\begin{equation}
      \int_X\om_j\wedge\omz^{n-1}\leq A,\qquad
 \left\|\frac{1}{V_{\omega_j}}\frac{\omega_j^n}{\omega_X^n}\right\|_{L^\infty(X,\omz^n)}\leq K
\end{equation}
and
\begin{equation}
 \frac{V_{\om_j}(B_{\om_j}(x,R_j))}{V_{\om_j}}
 \le c \frac{R_j^{2n}}{\log^n(e/R_j)}
\end{equation}
holds uniformly in $j$ as $R_j\to 0$, with $c=c(X,\omega_X, n,A,K)$.
Thus no uniform lower bound in \eqref{vol-opt} can have a right-hand side whose ratio to \(R^{2n}(\log(e/R))^{-n}\) tends to infinity as \(R\to0\).
\subsection{Main results: superlevel set estiamte for the Green function.} 
For a compact K\"ahler manifold $(X,\omega)$, let $G_\omega$ be the Green's function defined by 
$$\Delta_\omega G_\omega(x,\cdot)=-\delta_x(\cdot)+V_\omega^{-1} \qquad \mathrm{and} \qquad  \int_X G_\omega(x,\cdot)\omega^n=0.$$
In our previous work \cite{ZZentropy}, by further developing the idea in \cite{GPT} and \cite{WangZhou}, we established the optimal local volume non-collapsing property under the $q-$Nash entropy bound via a superlevel set estimate for the Green's function. By extending technique in \cite{ZZentropy}, we have the following estimate for the Green's function under the $L^p$ volume density condition.
\begin{theorem}\label{main-Green}
      Let \((X,\omz)\) be as above. For any \(A,K>0\) and \(1<p\leq\infty\), there is a constant \(C=C(X,\omz,n,A,p,K)>0\) such that for any K\"ahler metric satisfying \eqref{eq:hyp} and $x\in X$ there holds
      \begin{equation}\label{level set-Green}
            \mu_\omega(\{y\in X: |G_\omega(x,y)V_\omega|>t\})\le C t^{-\frac{n}{n-1}}\log^{\frac{n}{n-1}}(t+e)
      \end{equation}
      where $\mu_\omega (U):=\frac{1}{V_\omega}\int_U \omega^n$ for any subset $U\subset X$. 
\end{theorem}
We may mention that the exponent of logarithmic term of \reft{main-Green} is also optimal, see Remark \ref{rmk: opt-green}.

\subsection{About the proof}
We first prove \reft{main-Green}, which relies on an analogue of the $L^\infty$ estimate for the complex Monge-Amp\`ere equation in \cite[Lemma 3.3]{ZZentropy}.
To see optimality of the Green's function, we then establish the local volume estimate through a general assumption of superlevel estimate for the Green's function in Section \ref{sec:volume}. Any improvement of the exponents in \reft{main-Green} would then yields a stronger volume estimate, which is ruled out by the examples constructed in Section \ref{sec:global}.
 Finally, Section \ref{sec:examples} gives examples on a bounded ball and on compact K\"ahler manifolds to show the optimality.
\section{Superlevel estimates of the Green's function}\label{sec:greenproof}
In this section,we prove the superlevel estimates of the Green's function. We first prove an $L^\infty$ estimate for the complex Monge-Amp\`ere equation, which is an analogue of \cite[Lemma 3.3]{ZZentropy}. The proof follows a similar strategy, but under $L^p$ volume density condition.
\begin{lemma}\label{thm:Linfty}
Let \((X,\omz)\) be a compact K\"ahler manifold. Fix
\(A_1,K>0\) and \(1<p\leq\infty\).
We assume that \(\om\) is a K\"ahler metric such that $\theta\le A_1 \omega_X$ for some $\theta\in[\omega]$ and that f satisfies \(\|f\|_{L^p(X,\omega_X)}\leq K\). Let \(h\) be a smooth positive function, and suppose that \(\varphi\) solves
\begin{equation}\label{eq:auxMA}
 \frac{1}{V_\om}(\theta+\ddc\varphi)^n
 =\frac{h}{D}f\omz^n,\qquad
 D=\int_Xhf\omz^n,\qquad \sup_X\varphi=0.
\end{equation}
There is \(C=C(X,\omz,n,A_1,p,K)>0\) such that
\begin{equation}\label{eq:logLinfty}
 0\leq-\varphi+u_\theta
 \leq C\log\left(e+\frac{\sup_Xh}{D}\right),
\end{equation}
where
\(u_\theta=\sup\{u\in\PSH(X,\theta):u\leq0\}\) is the
plurisubharmonic envelope.
\end{lemma}

\begin{proof}
The equation is solvable by Yau's theorem \cite{Yau} and we normalize \(\sup_Xh=1\).

\smallskip\noindent\emph{Step 1. The auxiliary equation and comparison.}
This step closely follows the proof in \cite{GPT} (see also \cite[Lemma 3.3]{ZZentropy}). More precisely, we choose smooth
\(\theta\)-psh functions \(u_\beta\to u_\theta\) uniformly by
Berman's theorem \cite{Berman}, and smooth positive functions
\(\tau_k\) such that \(\tau_k(x)\) decreases to
\(x\chi_{\mathbb R_+}(x)\) as \(k\to\infty\), for every
\(x\in\mathbb R\). For \(s\geq0\), solve
\begin{equation}\label{eq:psiMAregularized}
 (\theta+\ddc\psi_{s,k,\beta})^n
 =\frac{\tau_k(-\varphi+u_\beta-s)}{B_{s,k,\beta}}
   (\theta+\ddc \varphi)^n,\qquad \sup_X\psi_{s,k,\beta}=0,
\end{equation}
where
\[
 B_{s,k,\beta}=\frac1V_\omega\int_X\tau_k(-\varphi+u_\beta-s)(\theta+\ddc \varphi)^n=\frac1D\int_X\tau_k(-\varphi+u_\beta-s)hf\omz^n.
\]
Since \(\psi_{s,k,\beta}\leq u_\theta\), for sufficiently large
\(\beta\) we have \(-\psi_{s,k,\beta}+u_\beta+1\geq 0\).
Choose the constants
\begin{equation}\label{eq:comparisonconstants}
 \varepsilon^{n+1}=B_{s,k,\beta}\left(\frac{n+1}{n}\right)^n,
 \qquad
 \Lambda=\left(\frac{n\varepsilon}{n+1}\right)^{n+1}
 =\frac{n}{n+1}B_{s,k,\beta},
\end{equation}
and set
\[
 \Phi=-\varepsilon(-\psi_{s,k,\beta}+u_\beta+1+\Lambda)^{n/(n+1)}
       -\varphi+u_\beta-s.
\]
Let \(x_0\) be a maximum point of \(\Phi\), and put
\(\Omega_{s,\beta}=\{-\varphi+u_\beta-s>0\}\).
If \(x_0\notin\Omega_{s,\beta}\), then
\[
 \Phi(x_0)\leq-\varepsilon
 (-\psi_{s,k,\beta}+u_\beta+1+\Lambda)^{n/(n+1)}\leq0,
\]
so the desired comparison follows immediately. Suppose instead
that \(x_0\in\Omega_{s,\beta}\), and write
\(\om_\varphi=\theta+\ddc\varphi\).
At this interior maximum, direct differentiation gives
\begin{align}
 0\geq\Delta_{\om_\varphi}\Phi &=\frac{n\varepsilon}{n+1} (-\psi_{s,k,\beta}+u_\beta+1+\Lambda)^{-1/(n+1)} \Delta_{\om_\varphi}(\psi_{s,k,\beta}-u_\beta)\notag\\
 &\quad+\frac{n\varepsilon}{(n+1)^2} (-\psi_{s,k,\beta}+u_\beta+1+\Lambda)^{-(n+2)/(n+1)} |\partial(\psi_{s,k,\beta}-u_\beta)|^2_{\om_\varphi}\notag\\
 &\quad-\Delta_{\om_\varphi}(\varphi-u_\beta)\notag\\
 &\ge\frac{n^2\varepsilon}{n+1}(-\psi_{s,k,\beta}+u_\beta+1+\Lambda)^{-\frac{1}{n+1}}(\tau_k(-\varphi+u_\beta-s)B^{-1}_{s,k,\beta})^{1/n}-n.
\end{align}
Therefore, at $x_0$,
\begin{align*}
 -\varphi+u_\beta-s
 &\leq\tau_k(-\varphi+u_\beta-s)\\
 &\leq B_{s,k,\beta}\left(\frac{n+1}{n\varepsilon}\right)^n
 (-\psi_{s,k,\beta}+u_\beta+1+\Lambda)^{n/(n+1)}\\
 &=\varepsilon(-\psi_{s,k,\beta}+u_\beta+1+\Lambda)^{n/(n+1)}.
\end{align*}
Thus \(\Phi(x_0)\leq0\). We have on $\Omega_s:=\{-\varphi+u_\theta-s>0\}$
$$ (-\varphi+u_\theta-s)^{\frac{n+1}{n}}\le C(n) B^{1/n}_{s,k,\beta}(-\psi_{s,k,\beta}+u_\beta+1+B_{s,k,\beta})+\epsilon_\beta$$
where $\epsilon_\beta\to 0$ as $\beta\to\infty$.

\smallskip\noindent\emph{Step 2. Derivation of the iteration inequality.}
Since by definition $u_\theta\le 0$, we have $u_\beta\le \epsilon_\beta$. Substituting the estimate from Step 1 into the exponential term, we obtain
\begin{align}
      \int_{\Omega_s} \exp \{\alpha\frac{(-\varphi+u_\theta-s)^{\frac{n+1}{n}}}{B_{s,k,\beta}^{1/n}}\}hf\omega_X^n&\le C e^{\alpha(B_{s,k,\beta}+\frac{\epsilon_\beta}{B_{s,k,\beta}})} \int_{\Omega_s} e^{-\alpha\psi_{s,k,\beta}}f\omega_X^n\notag\\
      &\le C e^{\alpha(B_{s,k,\beta}+\frac{\epsilon_\beta}{B_{s,k,\beta}})}
\end{align}
where in the last line, we have used the H\"older's inequality and then applied the \(\alpha\)-invariant (see \cite{Tian}) of $\omega_X$ to $\psi_{s,k,\beta}$.
Letting firstly $\beta\to \infty$ and then $k\to\infty$, we have
\begin{equation}\label{eq:exponent}
      \int_{\Omega_s} \exp \{\alpha\frac{(-\varphi+u_\theta-s)^{\frac{n+1}{n}}}{B_{s}^{1/n}}\}hf\omega_X^n\le C e^{\alpha B_s}
\end{equation}
where $B_s=\frac1V_\omega\int_{\Omega_s}(-\varphi+u_\theta-s)(\theta+\ddc \varphi)^n=\frac1D\int_{\Omega_s}(-\varphi+u_\theta-s)h f\omega_X^n.$ Then 
\begin{align}
B_s
&\le \frac1D\int_{\Omega_s}(-\varphi)hf\,\omega_X^n\notag\\
&\le \frac{\mu_h(\Omega_s)}{\alpha D} \log\left(\frac1{\mu_h(\Omega_s)}\int_{\Omega_s}e^{-\alpha\varphi}hf\,\omega_X^n\right)\notag\\
&\le \frac{\mu_h(\Omega_s)}{\alpha D}\log\frac{C}{\mu_h(\Omega_s)}\le C\log\frac{C}{\mu_h(\Omega_s)} \label{eq:B_s}
\end{align}
where $\mu_h(\Omega_s)=\int_{\Omega_s}hf\,\omega_X^n\le D$.
The second inequality is Jensen's inequality, while the third
follows from the $\alpha$-invariant theorem and H\"older's
inequality. Combining \eqref{eq:exponent} and \eqref{eq:B_s} we have 
\begin{align*}
B_s^{\frac{n}{n+1}}
&=\frac1D\int_{\Omega_s}
\frac{-\varphi+u_\theta-s}{B_s^{\frac1{n+1}}}
hf\,\omega_X^n\\
&\le \frac{\mu_h(\Omega_s)}{D}\left(\frac1{\mu_h(\Omega_s)}\int_{\Omega_s}\frac{(-\varphi+u_\theta-s)^{\frac{n+1}{n}}}{B_s^{1/n}}hf\,\omega_X^n\right)^{\frac{n}{n+1}}\\
&\le \frac{\mu_h(\Omega_s)}{D}\left[\frac1\alpha\log\left(\frac1{\mu_h(\Omega_s)}\int_{\Omega_s}\exp\left\{\alpha\frac{(-\varphi+u_\theta-s)^{\frac{n+1}{n}}}{B_s^{1/n}}\right\}hf\,\omega_X^n\right)\right]^{\frac{n}{n+1}}\\
&\le \frac C D\mu_h(\Omega_s)\log^{\frac{n}{n+1}}\frac{Ce^{\alpha B_s}}{\mu_h(\Omega_s)} \le \frac{C}{D}\mu_h(\Omega_s)\log^{\frac{n}{n+1}}\frac{C}{\mu_h(\Omega_s)},
\end{align*}
where the second and third inequalities follow from
H\"older's and Jensen's inequalities, respectively.
The last two inequalities follow from \eqref{eq:exponent}
and \eqref{eq:B_s}.
We then obtain, for $s\ge0$ and $r>0$, there exist constant $C_1,C_2>0$ depending on $X,\omega_X,n,A_1,p,K$ such that
\begin{equation}\label{iteration}
r\mu_h(\Omega_{s+r})
\le D B_s
\le \frac{C_1}{D^{1/n}}
\mu_h(\Omega_s)^{1+\frac1n}
\log\frac{C_2}{\mu_h(\Omega_s)}.
\end{equation}

\smallskip\noindent\emph{Step 3. A De Giorgi-type iteration with a logarithmic term.}
By a De Giorgi iteration with a logarithmic correction, we
choose sequences $\{s_i\}_{i=0}^{\infty}$ and
$\{r_i\}_{i=0}^{\infty}$, and set $\Omega_i:=\Omega_{s_i}$, where
\[
s_0=r_0=0,\qquad
s_i=s_{i-1}+r_i,\qquad
r_i=\frac{2C_1}{D^{1/n}}
\mu_h(\Omega_{i-1})^{1/n}
\log\frac{C_2}{\mu_h(\Omega_{i-1})}
\]
for $i\ge1$, as long as $\mu_h(\Omega_{i-1})>0$.
By \eqref{iteration},
\[
\mu_h(\Omega_i)
\le\frac12\mu_h(\Omega_{i-1})
\le 2^{-i}\mu_h(\Omega_0)
\le 2^{-i}D.
\]
The H\"older's inequality and $\sup_X h=1$ imply $D\le K\left(\int_X\omega_X^n\right)^{1-1/p}\le C$. Increasing $C_2$ if necessary, we may assume that
$t^{1/n}\log(C_2/t)$ is increasing for $0<t\le D$.
Thus, setting $s_\infty=\lim_{i\to\infty}s_i$, we obtain
\begin{align*}
s_\infty
&=\sum_{i=1}^{\infty}r_i\\
&=\frac{2C_1}{D^{1/n}}
\sum_{i=1}^{\infty}
\mu_h(\Omega_{i-1})^{1/n}
\log\frac{C_2}{\mu_h(\Omega_{i-1})}\\
&\le 2C_1\sum_{i=1}^{\infty}
2^{-\frac{i-1}{n}}
\left(\log\frac{C_2}{D}+(i-1)\log2\right)\\
&\le C\log\left(e+\frac1D\right).
\end{align*}
This completes the proof of Lemma \ref{thm:Linfty}.
\end{proof}

Now we apply the estimate from \refl{thm:Linfty} to the Green's function.
Under \eqref{eq:hyp}, a smooth representative \(\theta\in[\om]\)
can be chosen with \(\theta\leq A_1\omz\), where \(A_1\) depends
only on \(X,\omega_X,A\), see \cite[Proposition 3.1]{GPSS}.
Recall results in \cite{GPSS,GPSS2,GuedjTo} that there hold the Green bounds
\begin{equation}\label{eq:baseline}
 -V_\om\inf_{x,y\in X}G_\om(x,y)
 +\sup_x\int_X|G_\om(x,y)|\om^n(y)\leq C.
\end{equation}
In particular, choose a uniform
\(C_0>0\) such that
\begin{equation}\label{eq:positiveShift}
 G_\om(x,y)+\frac{C_0}{V_\om}>0,\qquad
 \int_X\left(G_\om(x,y)+\frac{C_0}{V_\om}\right)\om^n(y)=C_0.
\end{equation}
\begin{lemma}\label{prop:setintegral}
Under the hypotheses of \reft{main-Green}, for every 
\(E\subset X\) and
\(m:=V_\om^{-1}\int_E\om^n\in(0,1]\), we have 
\begin{equation}\label{eq:setintegral}
 \sup_{x\in X}\int_E|G_\om(x,y)|\om^n(y)
 \leq Cm^{1/n}\log(e/m)
\end{equation}
where \(C=C(X,\omz,n,A,p,K)>0\).
\end{lemma}
\begin{proof}
Choose \(u\) with \(\om=\theta+\ddc u\), \(\sup_Xu=0\). 
We apply \refl{thm:Linfty} with $f=\frac{1}{V_\omega}\frac{\omega^n}{\omega_X^n}$.  
Taking any smooth function \(0<h\leq1\) gives \(0\le u_\theta-\varphi\leq C\log(e/D)\), where $\varphi$ is the corresponding solution and $D=\frac{1}{V_\omega}\int_X h\omega^n$. Especially, Taking \(h\equiv 1\) gives
\(0\leq u_\theta-u\leq C\).
Let $v=\varphi-u$, and then
\begin{equation}\label{eq:oscv}
      -C\log(e/D)\le \varphi-u_\theta\le v\le u_\theta-u\le C.
\end{equation}
We calculate
\begin{align*}
      \Delta_\om v=&\mathrm{tr}_\omega(\theta+\ddc\varphi)-n\\
      \ge&n\left(\frac{(\theta+\ddc\varphi)^n}{\omega^n}\right)^{1/n}-n\\
      =&n D^{-1/n}h^{1/n}-n.
\end{align*}
and then apply the Green's formula to $v$ for any $x\in X$ 
\begin{align*}
      v(x)&=\frac1{V_\om}\int_Xv\om^n+\int_X\left(G_\om(x,y)+\frac{C_0}{V_\om}\right)
 (-\Delta_\om v(y))\om^n(y)\\
 &\le C-\frac{1}{D^{1/n}}\int_X (G_\omega(x,y)+\frac{C_0}{V_\om})h^{1/n}\omega^n
\end{align*}
The estimate of \eqref{eq:oscv} therefore implies
\begin{equation}\label{eq:smoothset}
 \int_X\left(G_\om(x,y)+\frac{C_0}{V_\om}\right)
 h(y)^{1/n}\om^n(y)\leq CD^{1/n}\log(e/D).
\end{equation}
Approximate \(\chi_E\) by smooth functions in \((0,1]\)
converging almost everywhere. Dominated convergence and
\eqref{eq:baseline} give the same bound over \(E\), with \(D\to m\), more explicitly,
\begin{equation*}
       \int_E\left(G_\om(x,y)+\frac{C_0}{V_\om}\right) \om^n(y)\leq Cm^{1/n}\log(e/m).
\end{equation*}
Finally,
\( |G_\om|\leq G_\om+2C_0/V_\om\), and
\(m\leq m^{1/n}\log(e/m)\). This proves \eqref{eq:setintegral}.
\end{proof}

\begin{proof}[Proof of \reft{main-Green}]
Fix \(x\), let \(E_t=\{y:V_\om|G_\om(x,y)|>t\}\), and set
\(m_t=V_\om^{-1}\int_{E_t}\om^n\). \refl{prop:setintegral} gives
\begin{equation}\label{eq:implicitTail}
      tm_t\le\int_{E_t}|G_\om(x,y)|\om^n(y)\leq Cm_t^{1/n}\log(e/m_t).
\end{equation}
We obtain $t\le Cm_t^{\frac1n-1}\log(e/m_t)$.
Since $0<m_t\le 1$, solving this implicit inequality for $m_t$ gives
\[
 m_t\leq C t^{-\frac{n}{n-1}}\log^{\frac{n}{n-1}}(e+t)
\]
which is exact \eqref{level set-Green}.
\end{proof}

\section{Local volume noncollapsing}\label{sec:volume}
For any open set \(U\subset X\), we denote
\begin{equation}\label{eq:lambdaDefinition}
 \lambda(U)=\inf\left\{
 \frac1{V_\om}\int_X|\nabla \psi|_\om^2\om^n: \psi\in H^1(X),
 \int_X \psi\om^n=0,\quad \frac1{V_\om}\int_U \psi^2\om^n=1
 \right\}.
\end{equation}
This is the global zero-mean variational quantity in (2.9) of \cite{ZZentropy}. To see \reft{main-Green} is optimal, we consider a more general setting.
\begin{lemma}[A Faber--Krahn type inequality]\label{lem:FK}
Let $X$ be an $n-$dimensional compact K\"ahler manifold, $\omega$ a K\"ahler metric and constants $a,L>0$. Assume the Green's funciton $G_\omega(x,y)$ satisfies that for any $x\in X$ 
      \begin{equation}\label{general level set-Green}
            \mu_\omega(\{y\in X: |G_\omega(x,y)V_\omega|>t\})\le L t^{-\frac{n}{n-1}}\log^{a}(t+e).
      \end{equation}
Then there is a constant \(c=c(X,\omz,n,a,L)>0\) such that, for every non-empty open subset
\(U\subset X\) with $m=\mu_\omega(U)=\frac1V_\omega \int_U \omega^n$,
\begin{equation}\label{eq:FK}
 \lambda_1(U)\geq\frac{c}{m^{1/n}\log^{\frac{a(n-1)}{n}}(e/m)}.
\end{equation}
\end{lemma}
\begin{proof}
We follow Step I.2 of \cite{ZZentropy}.
Let $v$ be a minimizer in \eqref{eq:lambdaDefinition},
whose existence and regularity are established in
\cite[Lemma 2.3]{ZZentropy}.
Its Euler--Lagrange equation is
\[
-\Delta_\om v=\lambda(U)
\left(\chi_Uv-\frac1{V_\om}\int_Uv\om^n\right),
\qquad \int_Xv\om^n=0.
\]
Normalize $v$ so that $\Vert v\Vert_{L^\infty(X)}=1$,
and fix $x_0\in X$ with $|v(x_0)|=1$.
Applying Green's formula, we obtain
\[
1=|v(x_0)|
\le\lambda(U)\int_U|G_\om(x_0,y)||v(y)|\om^n(y)
\le\lambda(U)\int_U|G_\om(x_0,y)|\om^n(y).
\]
Set $m=V_\om^{-1}\int_U\om^n\le 1$.
By the layer-cake representation and the assumed
superlevel estimate,
\begin{align*}
\int_U|G_\om(x_0,y)|\om^n(y)
&=\int_0^\infty
\frac1{V_\om}
\int_{U\cap\{V_\om|G_\om(x_0,\cdot)|>t\}}
\om^n\,dt\\
&\le 2m+\int_2^\infty
\min\left\{m,Lt^{-\frac n{n-1}}\log^a(e+t)\right\}\,dt\\
&\le C m^{1/n}
\left(\log\frac em\right)^{\frac{a(n-1)}n},
\end{align*}
where $C=C(n,a,L)>0$.
Consequently,
\[
1\le C\lambda(U)m^{1/n}
\left(\log\frac em\right)^{\frac{a(n-1)}n},
\]
which proves \eqref{eq:FK}.
\end{proof}

\begin{theorem}\label{thm: general vol-opt}
      Under the hypotheses of \refl{lem:FK}, we have 
      \begin{equation}\label{general vol-opt}
      \frac{V_\omega(B_\omega(x,R))}{V_\omega(X)}\ge c \frac{R^{2n}}{\log^{a(n-1)} (e/R)}, \forall x\in X, \forall R\in(0,1]
      \end{equation}
      where $c=c(X,\omega_X,n,a,L)>0$.
\end{theorem}
\begin{proof}
Fix $z\in X$ and write
$m(R)=\mu_\omega(B_\om(z,R))$ for $R\in(0,1]$.
Following Step I.3 of \cite{ZZentropy}, we first consider
the radii for which $m(R)\le1/2$ and define the Lipschitz function
\[
\eta(x)=
\begin{cases}
R-d_\om(z,x),&x\in B_\om(z,R),\\
0,&x\notin B_\om(z,R),
\end{cases}
\qquad
\bar\eta=\frac1{V_\om}\int_X\eta\om^n,\qquad
\psi=\eta-\bar\eta.
\]
Then $\int_X\psi\om^n=0$, $0\le\eta\le R$,
$|\nabla\eta|_\om\le 1$ and
$\eta\ge R/2$ on $B_\om(z,R/2)$.
Normalizing $\psi$ by $\bar{\psi}=\frac{\psi}{\Vert \psi\Vert_{L^2(B_\omega(z,R),\frac{\omega^n}{V_\omega})}}$.
Hence
\begin{equation}\label{eq:cutoffRayleigh}
\lambda(B_\om(z,R))
\le\int_X|\nabla\bar{\psi}|^2_\omega \frac{\omega^n}{V_\omega}
=\frac{V_\om^{-1}\int_X|\nabla\psi|_\om^2\om^n}
{V_\om^{-1}\int_{B_\om(z,R)}\psi^2\om^n}.
\end{equation}
The numerator satisfies
\begin{equation}\label{eq:cutoffEnergy}
\frac1{V_\om}\int_X|\nabla\psi|_\om^2\om^n
=
\frac1{V_\om}\int_{B_\om(z,R)}|\nabla\eta|_\om^2\om^n
\le m(R).
\end{equation}
For the denominator, expansion of the square gives
\begin{align*}
\frac1{V_\om}\int_{B_\om(z,R)}\psi^2\om^n
&=\frac1{V_\om}\int_{B_\om(z,R)}\eta^2\om^n
-2\bar\eta\frac1{V_\om}\int_{B_\om(z,R)}\eta\om^n
+m(R)\bar\eta^2\\
&=\frac1{V_\om}\int_{B_\om(z,R)}\eta^2\om^n
-(2-m(R))\bar\eta^2.
\end{align*}
H\"older's inequality implies
\[
\bar\eta^2
\le m(R)\frac1{V_\om}
\int_{B_\om(z,R)}\eta^2\om^n.
\]
Consequently,
\begin{align}
\frac1{V_\om}\int_{B_\om(z,R)}\psi^2\om^n
&\ge (1-m(R))^2\frac1{V_\om}
\int_{B_\om(z,R)}\eta^2\om^n\notag\\
&\ge \frac{R^2(1-m(R))^2}{4}m(R/2)
\ge \frac{R^2}{16}m(R/2).
\label{eq:cutoffDenominator}
\end{align}
Substitution in \eqref{eq:cutoffRayleigh} yields
\begin{equation}\label{eq:cutoffLambda}
\lambda(B_\om(z,R))
\le CR^{-2}\frac{m(R)}{m(R/2)}.
\end{equation}
Combining this with \eqref{eq:FK}, we obtain the relation
between the two concentric balls:
\begin{equation}\label{eq:twoRadii}
(R/2)^2m(R/2)
\le C m(R)^{1+\frac1n}
\log^{\frac{a(n-1)}n}\left(\frac{C}{m(R)}\right),
\end{equation}
where $C$ depends only on $n,a,L$. Now introduce
\[
R_j=2^{-j}R,\qquad m_j=m(R_j),\qquad j=0,1,\ldots.
\]
Since $m_j\le m(R)\le1/2$, applying \eqref{eq:twoRadii}
at radius $R_j$ gives
\begin{equation}\label{eq:volumeRecurrence}
R_{j+1}^2m_{j+1}
\le C m_j^{1+\frac1n}
\log^{\frac{a(n-1)}n}\left(\frac C{m_j}\right).
\end{equation}
Increasing $C$ if necessary, we may assume that $\Phi(t):=t^{1+\frac1n}\log^{\frac{a(n-1)}n}\left( \frac{C}{t}\right)$
is an increasing function on $(0,1]$. Set
\[
b(R)=\frac{\kappa R^{2n}}
{\log^{a(n-1)}(e/R)},
\qquad b_j=b(R_j).
\]
We claim \eqref{eq:volumeRecurrence} implies that there exists a small constant $\kappa\in(0,\frac12)$ such that $m(R)\ge b(R)$.
First, for each fixed smooth $\om$, small geodesic balls satisfy
\[
\lim_{j\to\infty}\frac{m_j}{R_j^{2n}}
=\frac{C(n)}{V_\om}>0.
\qquad\mathrm{and}\qquad
\frac{b_j}{R_j^{2n}}\longrightarrow0.
\]
Then there is $J=J(\om,z,R)$ such that $b_j\le m_j$
for every $j\ge J$. We next verify that this inequality can be propagated
backwards. Suppose that $b_j\le m_j$ for some $j\ge1$.
By \eqref{eq:volumeRecurrence},
\[
R_j^2b_j
\le R_j^2m_j
\le C m_{j-1}^{1+\frac1n}
\log^{\frac{a(n-1)}n}(\frac C{m_{j-1}})=C\Phi(m_{j-1}).
\]
By the monotonicity of the function $\Phi$, it therefore
suffices to show that
\[
C \Phi(b_{j-1})
\le R_j^2b_j.
\]
For $0<R\le1$, we have
\begin{align*}
\log\frac{C}{b(R)}
&=\log C+\log\frac1\kappa
  +2n\log\frac1R+a(n-1)\log\log\frac eR\\
&\le C \left(1+\log\frac1\kappa\right)\log\frac eR.
\end{align*}
Consequently,
\begin{align}
C\Phi(b(R))
&=C b(R)^{1/n+1}
\log^{\frac{a(n-1)}n}\left(\frac{C}{b(R)}\right)
\notag\\
&=C\kappa^{1/n}\frac{R^2}{{\log^{\frac{a(n-1)}n}\left(\frac eR\right)}}b(R)
\log^{\frac{a(n-1)}n}\left(\frac{C}{b(R)}\right)
\notag\\
&\le C \kappa^{1/n}
\left(1+\log \frac1\kappa\right)^{\frac{a(n-1)}n}
R^2b(R)\notag\\
&\le C\kappa^{1/n}
\left(1+\log \frac1\kappa\right)^{\frac{a(n-1)}n}
(R/2)^2b(R/2)\notag\\
&\le (R/2)^2b(R/2),
\label{eq:barrierStep}
\end{align}
provided that $\kappa=\kappa(n,a,L)>0$ is sufficiently small.
Applying \eqref{eq:barrierStep} at radius $R_{j-1}$
gives the desired inequality, and hence $b_{j-1}\le m_{j-1}$.
Backward induction from $J$ to zero therefore yields
$b_0\le m_0$, namely,
\[
m(R)\ge b(R)=
\frac{\kappa R^{2n}}
{(\log(e/R))^{a(n-1)}}.
\]
Finally, for $m(R)\ge1/2$,
since $0<R\le1$ and $\kappa\le1/2$, we have
\[
\frac{\kappa R^{2n}}{(\log(e/R))^{a(n-1)}}
\le\kappa\le\frac12\le m(R).
\]
Thus \eqref{general vol-opt} holds in all cases.
\end{proof}
\begin{remark}\label{rmk: opt-green}
      By \reft{thm: general vol-opt}, the estimate in \reft{main-Green} yields \reft{main-vol}. 
      Furthermore,  a Green's function superlevel estimate of the form \eqref{level set-Green} with logarithmic exponent less than $\frac{n}{n-1}$ would imply a local volume estimate of the form \eqref{vol-opt} with logarithmic exponent less than $n$. 
      In Section \ref{sec:examples}, we show that the the local volume estimate is optimal. 
      Together with the implication above, this shows that the exponent of the Green's function in \eqref{level set-Green} is optimal.
\end{remark}
\section{Examples}\label{sec:examples}

In this section, we first construct a family of smooth,
radially symmetric, strictly plurisubharmonic functions
$\{v_r\}_{r\in(0,1]}$ on $B_1(0)\subset\mathbb{C}^n$.
Set
\[
\omega_E=\sqrt{-1}\sum_{j=1}^{n}
\mathrm{d}z_j\wedge\mathrm{d}\bar z_j.
\]
The associated metrics $\omega_r=\ddc v_r$ satisfy
\[
\Vol_{\omega_r}\bigl(B_{\omega_r}(0,\rho_r)\bigr)
\le C\frac{\rho_r^{2n}}{\log^n(e/\rho_r)}
\qquad\text{and}\qquad
\frac{\omega_r^n}{\omega_E^n}\le1
\]
for some radii $\rho_r\in(0,1)$ with $\rho_r\to0$
as $r\to0$, where $C>0$ is independent of $r$.
We then glue these local metrics to a fixed background
K\"ahler metric to obtain analogous examples on a compact
K\"ahler manifold.

\subsection{An example on a bounded ball}\label{sec:local}

We first solve the radial complex Monge--Amp\`ere equation
for a general density.
Let $f=f(s)>0$ be continuous on $[0,1]$, and let $v$ be
a radial $C^2$ plurisubharmonic solution of
\begin{equation}\label{eq:radialCMA}
(\ddc v)^n=f(|z|^2)\omega_E^n
\quad\text{in }B_1,
\qquad v|_{\partial B_1}=0.
\end{equation}
Write the radial solution as $v=v(s)$, where $s=|z|^2$.
Its complex Hessian is
\[
\frac{\partial^2v(|z|^2)}
{\partial z_i\partial\bar z_j}
=v'(|z|^2)\delta_{ij}
+v''(|z|^2)\bar z_i z_j.
\]
The eigenvalues are $v'(s)$, of multiplicity $n-1$, and
$v'(s)+sv''(s)$, in the radial complex direction.
Introducing $Y(s)=sv'(s)$, equation
\eqref{eq:radialCMA} becomes
\[
\left(\frac{Y(s)}s\right)^{n-1}Y'(s)=f(s).
\]
The regularity of $v$ gives $Y(0)=0$. Hence
\begin{equation}\label{eq:generalY}
Y(s)=\left(n\int_0^s t^{n-1}f(t)\,dt\right)^{1/n},
\qquad
v(s)=-\int_s^1\frac{Y(t)}t\,dt.
\end{equation}
For the metric $\om=\ddc v(|z|^2)$, its radial and
tangential eigenvalues are
\begin{equation}\label{eq:eigen}
Y'(s),\qquad \frac{Y(s)}s.
\end{equation}
With the Riemannian convention
$g(\cdot,\cdot)=\om(\cdot,J\cdot)$, radial segments
from the origin have length
\begin{equation}\label{eq:radialDistance}
\rho(q)=d_\om(0,z)
=\sqrt2\int_0^q\sqrt{Y'(t^2)}\,dt,
\qquad |z|=q.
\end{equation}
Indeed, the radial part of the squared length of any
curve is $2Y'(q^2)(dq)^2$, and the angular part is
nonnegative. Integrating gives a lower bound by
$\rho(q)$, attained by a radial segment. Thus
\begin{equation}\label{eq:radialBallIdentity}
B_\om(0,\rho(q))=B_q.
\end{equation}
Radial integration and \eqref{eq:generalY} give
\begin{align}
\Vol_\om(B_\om(0,\rho(q)))
&=C(n)n\int_0^{q^2}s^{n-1}f(s)\,ds\notag\\
&=C(n)Y(q^2)^n.
\label{eq:radialVolume}
\end{align}

Using \eqref{eq:radialDistance} and
\eqref{eq:radialVolume}, we compute the following example.
For $0<r<e^{-1}$, specify the right-hand side of
\eqref{eq:radialCMA} by
\begin{equation}\label{eq:densityRadial}
f_r(s)=
\begin{cases}
1,&0\le s\le r^2,\\[3pt]
\displaystyle
\left(\frac{r^2}{s}\right)^n
\left(1+\log(s/r^2)\right)^{n-1},
&r^2<s\le1.
\end{cases}
\end{equation}
Substitution into \eqref{eq:generalY} gives
\begin{equation}\label{eq:Yprofile}
Y_r(s)=
\begin{cases}
s,&0\le s\le r^2,\\[2pt]
r^2\left(1+\log(s/r^2)\right),
&r^2<s\le1.
\end{cases}
\end{equation}
Compute
\begin{equation}\label{eq:modelPotential}
v_r(z)
=-\int_{|z|^2}^1\frac{Y_r(t)}t\,dt
=
\begin{cases}
\displaystyle
|z|^2-r^2-r^2\left(T+\frac{T^2}{2}\right),
&0\le|z|\le r,\\[5pt]
\displaystyle
r^2\left(
\log\left(\frac{|z|^2}{r^2}\right)
+\frac12\log^2\left(\frac{|z|^2}{r^2}\right)
-T-\frac{T^2}{2}
\right),
&r<|z|\le1,
\end{cases}
\end{equation}
and $T=2\log(1/r)$.
The function $Y_r$ is continuously differentiable and
increasing; its second derivative jumps at $r^2$.
Moreover,
\begin{equation}\label{eq:modelYBounds}
Y_r'(s)=
\begin{cases}
1,&0\le s\le r^2,\\[2pt]
\displaystyle\frac{r^2}{s},&r^2<s\le1.
\end{cases}
\end{equation}
Note that
\[
0<f_r\le1.
\]
Choose $q_r=\sqrt r$ and
$\rho_r=d_{\om_r}(0,\partial B_{q_r})$.
Using \eqref{eq:radialDistance} and
\eqref{eq:modelYBounds}, we obtain
\[
\rho_r=\sqrt2r\left(1+\frac12\log(1/r)\right).
\]
Since $Y_r(q_r^2)=r^2(1+\log(1/r))$, the metric-ball
identity and \eqref{eq:radialVolume} imply
\begin{equation}\label{eq:volumeOptimal}
\Vol_{\om_r}(B_{\om_r}(0,\rho_r))
=C(n)r^{2n}\left(1+\log(1/r)\right)^n
\le C(n)\frac{\rho_r^{2n}}{\log^n(e/\rho_r)}
\end{equation}
for any sufficiently small $r>0$. Next, we construct smooth examples by regularizing $Y_r$. Extend $Y_r$ to $\mathbb R$ by
\[
Y_r(s)=
\begin{cases}
s,&s\le r^2,\\[2pt]
r^2\left(1+\log(s/r^2)\right),&s\ge r^2.
\end{cases}
\]
Let $\tau_\delta$ be a nonnegative even smooth convolution
kernel on $\mathbb R$, of integral one and support in
$[-\delta,\delta]$.
For $0<\delta<r^2/4$, put
\begin{equation}\label{eq:smoothedPotential}
Y_{r,\delta}(s)
=(\tau_\delta*Y_r)(s)
=\int_{\mathbb R}\tau_\delta(t)Y_r(s-t)\,dt
=\int_{-\delta}^{\delta}\tau_\delta(t)Y_r(s-t)\,dt.
\end{equation}
and
\begin{equation}
v_{r,\delta}(z)
=-\int_{|z|^2}^1\frac{Y_{r,\delta}(t)}t\,dt,
\qquad
\om_{r,\delta}=\ddc v_{r,\delta}.
\end{equation}
The potential is smooth at the origin and satisfies
\begin{gather}
v_{r,\delta}|_{\partial B_1}=0,\notag\\
(\ddc v_{r,\delta})^n
=f_{r,\delta}(|z|^2)\omega_E^n,\qquad
f_{r,\delta}(s)
=\left(\frac{Y_{r,\delta}(s)}s\right)^{n-1}
Y_{r,\delta}'(s),
\quad 0<f_{r,\delta}\le1.
\label{eq:smoothedCMA}
\end{gather}
For each fixed $r$, as $\delta\to0$,
$Y_{r,\delta}\to Y_r$ uniformly on $[0,1]$ and
$Y_{r,\delta}'\to Y_r'$ everywhere. Since $0<Y_r'\le1$ and
\[
0<Y_{r,\delta}'(s)
=\int_{\mathbb R}\tau_\delta(u)Y_r'(s-u)\,du
\le1,
\]
we have
\[
\left|
\sqrt{Y_{r,\delta}'(t^2)}
-\sqrt{Y_r'(t^2)}
\right|\le1.
\]
Applying dominated convergence to
\eqref{eq:radialDistance} gives
\begin{equation}\label{eq:distanceConvergence}
\sup_{0\le q\le1}
|\rho_{r,\delta}(q)-\rho_r(q)|
\le\sqrt2\int_0^1
\left|
\sqrt{Y_{r,\delta}'(t^2)}
-\sqrt{Y_r'(t^2)}
\right|\,dt
\longrightarrow0
\end{equation}
as $\delta\to 0$. For $0\le q\le1$,
\begin{equation}\label{eq:volumeConvergence}
\Vol_{\om_{r,\delta}}
\bigl(B_{\om_{r,\delta}}(0,\rho_{r,\delta}(q))\bigr)
=C(n)Y_{r,\delta}(q^2)^n
\longrightarrow C(n)Y_r(q^2)^n.
\end{equation}
Recall that $q_r=\sqrt r$ and set $\rho_r:=\rho_r(q_r)$.
For each fixed sufficiently small $r>0$,
\eqref{eq:distanceConvergence} and
\eqref{eq:volumeConvergence} allow us to choose
$0<\delta=\delta(r)<r^2/4$ such that
\[
\frac12\rho_r
\le\rho_{r,\delta}(q_r)\le2\rho_r
\]
and
\begin{align*}
\frac12\Vol_{\om_r}(B_{\om_r}(0,\rho_r))
&\le
\Vol_{\om_{r,\delta}}
\bigl(B_{\om_{r,\delta}}(0,\rho_{r,\delta}(q_r))\bigr)\\
&\le
2\Vol_{\om_r}(B_{\om_r}(0,\rho_r)).
\end{align*}
Combining these inequalities with \eqref{eq:volumeOptimal},
we obtain for any sufficiently small $r>0$
\[
\Vol_{\om_{r,\delta}}
\bigl(B_{\om_{r,\delta}}(0,\rho_{r,\delta}(q_r))\bigr)
\le C
\frac{\rho_{r,\delta}(q_r)^{2n}}
{\log^n\left(e/\rho_{r,\delta}(q_r)\right)},
\]
where $C>0$ is independent of $r$ and of the choice of
$\delta=\delta(r)$.
\subsection{Examples on compact K\"ahler manifolds}
\label{sec:global}

Let $(X,\om_X)$ be any given compact K\"ahler manifold
of complex dimension $n>1$. Without loss of generality, we
fix a coordinate ball $B_1$ about $x_0$, and write
$\om_X=\ddc\psi$ there.
Adjusting the potential by a pluriharmonic function
and rescaling the chart, we may suppose
\[
\psi(0)=0,\qquad
c|z|^2\le\psi(z)\le C|z|^2.
\]
Choose fixed radii $0<R_0<R_1<1$ and $\varepsilon>0$
so that $\psi<\varepsilon$ on $B_{R_0}$ and
$\psi>4\varepsilon$ on $B_1\setminus B_{R_1}$. We consider the smooth plurisubharmonic function $v_{r,\delta}$ constructed in $B_1(0)$. 
Since \begin{align*}
\|v_{r,\delta}\|_\infty
&=-v_{r,\delta}(0)
=\int_0^1\frac{Y_{r,\delta}(t)}{t}\,dt\le\int_0^1\frac{Y_r(t)}{t}\,dt\\
&=r^2\left(
1+2\log(1/r)+2\log^2(1/r)
\right),
\end{align*}
there exists a sufficiently small $r_0>0$ such that,
for every $0<r<r_0$ and sufficiently small
$\delta=\delta(r)>0$, the smoothed potential satisfies
$\|v_{r,\delta}\|_\infty<\varepsilon/2$.
Recall that
\[
\max\{a,b\}=\frac12(a+b+|a-b|).
\]
Using the even convolution kernel introduced above, define
\[
\sigma_\varepsilon(t)
=\int_{-\varepsilon/2}^{\varepsilon/2}
|t-u|\tau_{\varepsilon/2}(u)\,du.
\]
Then $\sigma_\varepsilon$ is smooth and convex,
with $|\sigma_\varepsilon'|\le1$, and agrees with
$|t|$ for $|t|\ge\varepsilon/2$.
Thus the regularized maximum of
$v_{r,\delta}+2\varepsilon$ and $\psi$ is explicitly
\[
\frac12\left(
v_{r,\delta}+2\varepsilon+\psi
+\sigma_\varepsilon(v_{r,\delta}+2\varepsilon-\psi)
\right)
\quad\text{on }B_1.
\]
It equals $v_{r,\delta}+2\varepsilon$ on $B_{R_0}$
and $\psi$ on $B_1\setminus B_{R_1}$.
Taking $\ddc$ and extending by $\om_X$ outside
$B_{R_1}$ gives a global smooth K\"ahler metric
$\om_{r,\delta}$ such that
\begin{equation}\label{eq:globalMetric}
\om_{r,\delta}=\ddc v_{r,\delta}
\quad\text{on }B_{R_0},\qquad
[\om_{r,\delta}]=[\om_X],\qquad
V_{\om_{r,\delta}}=V_{\om_X}.
\end{equation}
For the background $\om_X$ in \eqref{eq:hyp}, we have
\[
\sup_{r,\delta}
\left\|
\frac{\om_{r,\delta}^n}{V_{\om_X}\om_X^n}
\right\|_{L^\infty(X)}
<\infty,
\qquad
\int_X\om_{r,\delta}\wedge\om_X^{n-1}
=\int_X\om_X^n.
\]
Thus the family satisfies the compact hypotheses with
fixed constants, even with a uniform normalized
$L^\infty$ density bound. Use the fixed ball $B_{R_0}$ for the radial computations,
and choose $q_r=\sqrt{rR_0}$.
For sufficiently small $r$, we have $q_r<R_0$.
Every path from the origin which leaves $B_{q_r}$
has already spent at least the radial distance to
$\partial B_{q_r}$.
Radial segments attain that distance.
Consequently, the geodesic ball in the global metric satisfies
\[
B_{\om_{r,\delta}}(x_0,\rho_{r,\delta})=B_{q_r}.
\]
Since the global metric agrees with $\ddc v_{r,\delta}$
on this coordinate ball.
Thus the volume comparison established for the local
smooth metric also holds for the global metric.
Since total volume is fixed,
\begin{equation}\label{eq:globalVolumeSharp}
\frac{
\Vol_{\om_{r,\delta}}
\bigl(B_{\om_{r,\delta}}(x_0,\rho_{r,\delta})\bigr)
}{V_{\om_X}}
\le C
\frac{\rho_{r,\delta}^{2n}}
{\log^n(e/\rho_{r,\delta})},
\qquad
\rho_{r,\delta}=\rho_{r,\delta}(q_r).
\end{equation}
The comparison in \eqref{eq:globalVolumeSharp} holds
for all $0<r<r_0$ and sufficiently small
$\delta=\delta(r)$, with $C>0$ independent
of $r$ and of the sufficiently small choices of $\delta$.
This proves the sharpness of local volume
noncollapsing.

\section*{Declaration of AI use}
The authors used GPT-6.1 Sol (OpenAI) to assist with mathematical exploration, literature searches, and manuscript preparation. All mathematical arguments, computations, and references were independently verified by the author, who takes full responsibility for the final manuscript.

\end{document}